\ifdefined\pdfminorversion\pdfminorversion=7\relax\fi
\documentclass[11pt,a4paper,reqno]{amsart}
\usepackage[T1]{fontenc}
\usepackage{lmodern,amssymb,graphicx}
\usepackage[expansion=false]{microtype}
\usepackage[hmargin=28mm,vmargin=29mm,headheight=14pt,headsep=8mm]{geometry}
\usepackage{xcolor}
\definecolor{link}{RGB}{25,69,100}
\usepackage[colorlinks,allcolors=link,bookmarksnumbered=true]{hyperref}
\hypersetup{pdftitle={A discretely Lindel\"of space which is not Lindel\"of},
  pdfsubject={Article prepared with GPT 6.3},
  pdfauthor={Gabriel Fernandes, Renan Maneli Mezabarba, Vinicius de Oliveira Rodrigues}}
\newtheorem{theorem}{Theorem}[section]
\newtheorem{lemma}[theorem]{Lemma}
\newtheorem*{problem}{Problem}
\DeclareMathOperator{\cf}{cf}
\DeclareMathOperator{\cl}{cl}
\newcommand{\Lo}{Lindel\"of}
\newcommand{\N}{\omega}
\newcommand{\U}{\mathcal U}
\newcommand{\W}{\mathcal W}
\newcommand{\res}{\mathord{\upharpoonright}}
\numberwithin{equation}{section}
\title[Discrete reflection of the Lindel\"of property]{A discretely Lindel\"of space which is not Lindel\"of}
\author[G. Fernandes]{Gabriel Fernandes}
\address{Department of Mathematics, Institute of Mathematics and Computer
Sciences, University of S\~ao Paulo, S\~ao Carlos, SP, Brazil}
\email{fernandes@icmc.usp.br}

\author[R. M. Mezabarba]{Renan Maneli Mezabarba}
\address{Department of Exact Sciences, State University of Santa Cruz,
Ilh\'eus, BA, Brazil}
\email{rmmezabarba@uesc.br}

\author[V. de Oliveira Rodrigues]{Vinicius de Oliveira Rodrigues}
\address{Department of Mathematics, Institute of Mathematics, Statistics
and Computer Science, University of S\~ao Paulo, S\~ao Paulo, SP, Brazil}
\email{vinior@ime.usp.br}
\date{14 December 2026}

\begin{document}

\begin{abstract}
We give a negative answer in ZFC to Arhangel'ski\u{\i}'s question
whether a regular space is \Lo{} whenever the closure of each of its
discrete subspaces is \Lo. For every singular cardinal \(\mu\) of
countable cofinality we construct a zero-dimensional Tychonoff space
which is not \Lo, in which every discrete subspace has size at most
\(\mu\) and every subset of size at most \(\mu\) has \Lo{} closure.
\end{abstract}

\maketitle

\section{Introduction}

A theorem of Tkachuk~\cite[Lemma~4.13]{tkachuk} states that every
noncompact Hausdorff space contains a discrete subspace whose closure
is noncompact. In 1995, Arhangel'ski\u{\i}~\cite[Proposition~11 and
Note~15]{arh} gave another proof of this theorem and asked whether
a similar result holds for the \Lo{} property.

Following Peng and Tall~\cite{pt}, we say that a space \(X\) is
\emph{discretely \Lo} if the closure of every discrete subspace
of \(X\) is \Lo.
Arhangel'ski\u{\i} used the term \emph{strongly discretely \Lo}.
In the terminology adopted here, his question reads as follows.

\begin{problem}[{Arhangel'ski\u{\i}~\cite[Problem~14]{arh}}]
Is every regular discretely \Lo{} space \Lo?
\end{problem}

The first partial answers appeared in the very paper in which the
question was posed. Arhangel'ski\u{\i} proved that every discretely
\Lo{} space is linearly \Lo{} and that the answer to his question
is affirmative for countably paracompact spaces~\cite[Lemma~6 and
Theorem~7]{arh}.

Since then, this question has motivated a good deal of research
\cite{atw00,ab98,bs18,bs22,jtw,tw}, some of which we shall recall
in Section~\ref{attacks}. Several affirmative answers have been
obtained under additional assumptions. On the other hand, as
recently as 2018, Bella and Spadaro~\cite[Section~3]{bs18} observed
that apparently not even a consistent \(T_1\) counterexample was known.

In this paper we give a negative answer to Arhangel'ski\u{\i}'s
question in ZFC.

\begin{theorem}\label{main}
For every singular cardinal \(\mu\) of countable cofinality there is
a zero-dimensional Tychonoff space \(X\) which is not \Lo{} and
satisfies the following conditions.
\begin{enumerate}
\item[\rm (i)] Every discrete subspace of \(X\) has cardinality at most \(\mu\).
\item[\rm (ii)] If \(E\subseteq X\) and \(|E|\le\mu\), then \(\cl_X E\) is \Lo.
\end{enumerate}
\end{theorem}

In particular, \(X\) is discretely \Lo. In fact, the closure of
every countable union of discrete subspaces of \(X\) is \Lo.

The construction is given in Section~\ref{construction}.
In Section~\ref{comments} we return to the arguments discussed in
Section~\ref{attacks} to see what happens when we apply them to
our example.

Throughout the paper, all spaces are assumed to be regular and \(T_1\).

\newpage
\section{The road so far}\label{attacks}

We shall discuss four approaches to Arhangel'ski\u{\i}'s problem,
the results obtained by each of them and the difficulties encountered
in trying to obtain a general answer.

It seems natural to begin by seeing how far the proof of Tkachuk's
theorem will take us. This will also explain the occurrence of
singular cardinals of countable cofinality in Theorem~\ref{main}.

\subsection{Repeating the proof of the compact case}\label{attack1}
In the proof of the compact case, Arhangel'ski\u{\i} starts with
an open cover of least cardinality without a finite subcover.
As he goes through the cover, he chooses, whenever possible, a point
in the current member outside the union of the preceding ones
\cite[Proposition~11]{arh}. He uses the same idea for \Lo{}
closures in \cite[Lemma~6]{arh}. We give a version of the argument
which produces a free sequence, as in the proof of
\cite[Theorem~3.1]{atw}.

Suppose that \(Y\) is discretely \Lo{} and some open cover of \(Y\)
has no countable subcover. Choose a subcover
\(\U=\{U_\alpha:\alpha<\nu\}\) of least cardinality \(\nu\).

At stage \(\alpha<\nu\), put
\(A_\alpha=\{y_\xi:\xi<\alpha\}\) and choose a countable
\(\mathcal V_\alpha\subseteq\U\) covering \(\cl_Y A_\alpha\)
and containing \(U_\alpha\). Then choose
\[
              y_\alpha\in Y\setminus
              \bigcup_{\xi\le\alpha}\bigcup\mathcal V_\xi .
\]
Suppose that the points have been chosen up to, but excluding,
stage \(\alpha\). For every \(\xi<\alpha\) we have
\begin{equation}\label{free}
 \cl_Y\{y_\eta:\eta<\xi\}
 \ \subseteq\ \bigcup\mathcal V_\xi
 \ \subseteq\ Y\setminus\cl_Y\{y_\eta:\xi\le\eta<\alpha\}.
\end{equation}
Indeed, the open set in the middle misses every \(y_\eta\) for
\(\xi\le\eta<\alpha\). Thus the sequence chosen so far is free, hence discrete.
Its closure is \Lo, so we can choose \(\mathcal V_\alpha\).
Through stage \(\alpha\) we have used at most
\(\max\{\aleph_0,|\alpha|\}<\nu\) members of \(\U\), so \(y_\alpha\) can be chosen.
Formula~\eqref{free} also holds for \(\alpha=\nu\).

Now countably many \(U_\alpha\)'s cover the closure of the whole
sequence. Their indices must be cofinal in \(\nu\), since
\(y_\gamma\) misses every \(U_\alpha\) with \(\alpha\le\gamma\).
Hence \(\cf\nu=\N\).

Here is the difficulty. A finite subfamily always has bounded
indices, whereas a countable one may have unbounded indices.
The argument leaves precisely the case in which \(\nu\) is singular
of countable cofinality. Arhangel'ski\u{\i} ruled out this case
for countably paracompact spaces~\cite[Theorem~7]{arh}, and
Alas, Tkachuk and Wilson for countably metacompact
spaces~\cite[Theorem~2.10]{atw00}.

\subsection{Bounding a cardinal invariant}\label{attack2}
Write \(s(Y)\) and \(t(Y)\) for the spread and the tightness of
\(Y\), respectively. We take both to be infinite.
Suppose that \(Y\) and \(\U\) are as above. The free
sequence has length \(\nu\ge\aleph_\omega\), so \(s(Y)\ge\nu\).
Also \(t(Y)\ge\nu\). Indeed, if \(\theta=t(Y)^+\le\nu\), let \(A_\theta=\{y_\eta:\eta<\theta\}\) and put
\[
 F_\xi=\cl_Y\{y_\eta:\xi\le\eta<\theta\}\quad(\xi<\theta).
\]
The sets \(F_\xi\) are closed in the \Lo{} space \(\cl_Y A_\theta\).
Every countable subfamily has nonempty intersection by regularity
of \(\theta\).
Take \(p\in\bigcap_{\xi<\theta}F_\xi\). Some subset of \(A_\theta\)
of size at most \(t(Y)\) has \(p\) in its closure. Its indices are
bounded in \(\theta\), so \(p\in\cl_Y A_\xi\) for some
\(\xi<\theta\), contrary to~\eqref{free} with \(\alpha=\theta\).

Arhangel'ski\u{\i} and Buzyakova~\cite{ab} proved that a
discretely \Lo{} Tychonoff space of countable tightness is \Lo,
and Alas, Tkachuk and Wilson~\cite{atw} extended this to Hausdorff
spaces.
Peng and Tall~\cite[Lemma~2.8]{pt} record, with a reference to
Alas~\cite{alas}, that a discretely \Lo{} space is \Lo{} if its
spread, its tightness or the supremum of the cardinalities of its free
sequences is below \(\aleph_\omega\). Under additional hypotheses,
cardinal arithmetic can be used to obtain such bounds
\cite[Theorems~2.9 and~2.12]{pt}, \cite[Corollary~3.4]{jtw}.

The first possible length of the sequence in
Section~\ref{attack1} is thus \(\aleph_\omega\). If we try to
apply the intersection argument to the whole sequence at this
length, a countable set of indices may already be cofinal.

\subsection{Passing through linearly Lindel\"of spaces}\label{attack3}
A space is \emph{linearly \Lo} if every open cover linearly ordered
by inclusion has a countable subcover. Every discretely \Lo{} space
is linearly \Lo{} \cite[Lemma~6]{arh}. Indeed, if such a cover
has no countable subcover, every subcover must be cofinal in the
chain. The least size of a subcover is therefore the cofinality
of the chain, a regular uncountable cardinal, contrary to
Section~\ref{attack1}.

Many theorems show that a linearly \Lo{} space with some additional
property is \Lo. Each of them answers Problem~14 in the
corresponding class. Examples are the spaces in which the closed
nowhere dense sets are \Lo{} \cite[Theorem~2.5]{pt}, the spaces
in which \(\cl_Y A\setminus A\) is a \(G_\delta\)-set for every
discrete \(A\) \cite[Theorem~2.4]{pt}, and the monotonically normal
spaces \cite[Theorems~3.14(a) and~3.17]{jtw}.
Juh\'asz and Szentmikl\'ossy~\cite[Theorem~6]{jsz} used pcf theory
to show that a linearly \Lo{} space is \Lo{} if each of its subsets
of size \(\aleph_\omega\) has a complete accumulation point.

Linearly \Lo{} spaces need not be \Lo. The first example is due to
Mi\v{s}\v{c}enko~\cite{mis}, and others were constructed
in \cite{ab98,kl,kunen,pavlov}, some of them under additional
axioms.

If a discretely \Lo{} space \(Y\) fails to be \Lo,
the results above give two obstructions. Some closed nowhere
dense \(F\subseteq Y\) fails to be \Lo, so \(F\) cannot lie in
the closure of a discrete set. Also, some subset of \(Y\) of
size \(\aleph_\omega\) has no complete accumulation point.
The bound on tightness in Section~\ref{attack2} rules out,
for instance, the first countable example of Pavlov~\cite{pavlov}.

\subsection{Finding a closed subspace with a dense discrete set}\label{attack4}
A positive answer would follow if every non-\Lo{} space had a
closed non-\Lo{} subspace with a dense discrete set. This is the
idea behind the argument of Tkachuk and Wilson for monotonically
normal spaces \cite[Proposition~3.10 and Corollary~3.11]{tw}.
In the nonparacompact case, the Balogh--Rudin theorem gives a
closed copy of a stationary subset of a regular uncountable
cardinal. Its isolated points are dense and its bounded open
initial intervals have no countable subcover.
In the paracompact case a non-\Lo{} space has an uncountable
closed discrete subspace.

For arbitrary regular spaces, the difficulty is to find a single
discrete set whose closure contains a closed non-\Lo{} subspace.
Given such a subspace \(F\), one might try to find, for each
\(x\in F\), a discrete \(D_x\subseteq Y\setminus F\) with \(x\in\cl_Y D_x\).
What would ensure that one discrete set works for all of \(F\)?

\section{The desired space}\label{construction}

Fix a singular cardinal \(\mu\) of countable cofinality. We shall
write \(X\) as the union of an increasing family
\((H_\beta)_{\beta<\mu^+}\) of closed \Lo{} subspaces. Every set of
size at most \(\mu\) will then lie in some \(H_\beta\). To prove
that \(X\) is discretely \Lo{} it will suffice to bound the size
of its discrete subspaces by \(\mu\).

\subsection{The space and its cover}\label{space}
By Shelah's scale theorem~\cite[Theorem~II.1.5]{shelah}, we can
choose a strictly increasing sequence \((\kappa_n)_{n<\omega}\)
of uncountable regular cardinals with supremum \(\mu\) such that
\(\prod_{n<\omega}\kappa_n\) admits a scale
\((f_\beta)_{\beta<\mu^+}\). This means that
\(f_\beta<^*f_\gamma\) whenever \(\beta<\gamma<\mu^+\) and that
for each \(g\in\prod_{n<\omega}\kappa_n\) there is a
\(\beta<\mu^+\) with \(g<^*f_\beta\), where
\[
 g<^*f \quad\Longleftrightarrow\quad
 (\exists m<\omega)(\forall n\ge m)\ g(n)<f(n).
\]

Give \(K=\prod_{n<\omega}(\kappa_n+1)\) the compact product topology,
using the order topology on each factor. Put
\[
 X=\{x\in K:x(n)<\kappa_n\text{ for infinitely many }n\}.
\]
For \(\beta<\mu^+\) and \(m,n<\omega\), set
\begin{align*}
 D_{\beta,n}&=\{x\in K:x(n)\le f_\beta(n)\},\\
 B_{\beta,m}&=K\setminus\bigcup_{n\ge m}D_{\beta,n},\\
 H_\beta&=\bigcap_{m<\omega}\bigcup_{n\ge m}D_{\beta,n}.
\end{align*}

\begin{figure}[htbp]
  \centering
  \includegraphics[width=\linewidth]{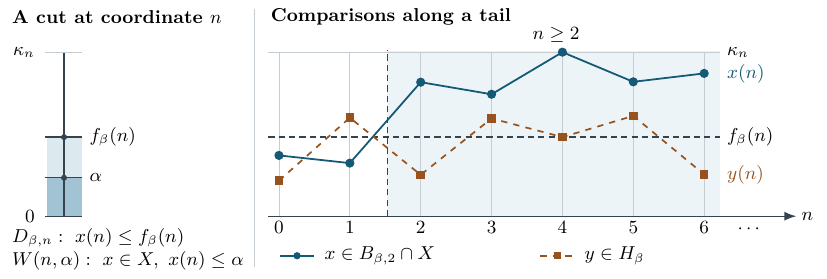}
  \caption{On the left, the two shaded intervals give the allowed
  values of \(x(n)\) for \(D_{\beta,n}\) and \(W(n,\alpha)\) in the
  case \(\alpha<f_\beta(n)\). On the right, continue both sequences
  below \(\kappa_n\), with \(x(n)>f_\beta(n)\) for all \(n\ge 2\)
  and \(y(n)\le f_\beta(n)\) for every even \(n\).
  Then \(x\in B_{\beta,2}\cap X\) and \(y\in H_\beta\).}
  \label{fig:cuts}
\end{figure}

For \(n<\omega\) and \(\alpha<\kappa_n\), put
\[
 W(n,\alpha)=\{x\in X:x(n)\le\alpha\}.
\]
The set \(B_{\beta,m}\) consists of those sequences \(x\in K\) with
\(x(n)>f_\beta(n)\) for all \(n\ge m\), and \(H_\beta\) of those
with \(x(n)\le f_\beta(n)\) for infinitely many \(n\).
Figure~\ref{fig:cuts} illustrates both conditions.

Give \(X\) the topology generated by its subspace topology
and the sets \(X\cap B_{\beta,m}\). Each \(D_{\beta,n}\) is
clopen in \(K\), since \([0,f_\beta(n)]\) is clopen in
\(\kappa_n+1\). Hence each \(B_{\beta,m}\) is closed in \(K\).
A clopen base for \(X\) consists of the sets
\begin{equation}\label{basic}
 X\cap C\cap\bigcap_{j<q}B_{\beta_j,m_j},\qquad
 C=\{x\in K:x(n)\in V_n\text{ for all }n\in a\},
\end{equation}
where \(q<\omega\), \(a\subseteq\omega\) is finite and \(V_n\)
is clopen in \(\kappa_n+1\) for each \(n\in a\). We call \(C\)
a clopen cylinder. Thus \(X\) is zero-dimensional and Hausdorff,
hence Tychonoff.

Since \(f_\beta(n)<\kappa_n\), the definitions give
\(H_\beta\subseteq\bigcap_{m<\omega}\bigcup_{n\ge m}
\{x\in K:x(n)<\kappa_n\}=X\). Also,
\[
 X\setminus H_\beta
 =X\cap\bigcup_{m<\omega}
        \left(K\setminus\bigcup_{n\ge m}D_{\beta,n}\right)
   =\bigcup_{m<\omega}(X\cap B_{\beta,m}).
\]
Thus \(H_\beta\) is closed in \(X\). If \(\beta<\gamma\), then
\(D_{\beta,n}\subseteq D_{\gamma,n}\) eventually, so
\(H_\beta\subseteq H_\gamma\). To see that
\(X=\bigcup_{\beta<\mu^+}H_\beta\), take \(x\in X\) and form \(g\)
by replacing each entry \(x(n)=\kappa_n\) by zero. Choose \(\beta\)
with \(g<^*f_\beta\). Then \(x(n)=g(n)<f_\beta(n)\) at infinitely
many unchanged coordinates, so \(x\in H_\beta\).

\begin{figure}[htbp]
  \centering
  \includegraphics[width=.93\linewidth]{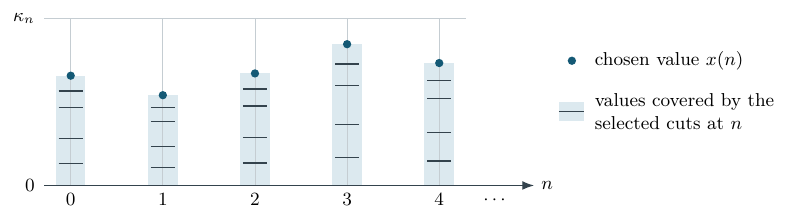}
  \caption{The choice of \(x\) outside a countable subfamily
  \(\mathcal V\) of the coordinate cover. At coordinate \(n\),
  \(x(n)\) is strictly above every selected endpoint \(\alpha\)
  and below \(\kappa_n\).}
  \label{fig:cover}
\end{figure}

Consider the family of clopen sets
\[
 \W=\{W(n,\alpha):n<\omega,\ \alpha<\kappa_n\}.
\]
For each \(y\in X\) there is an \(n\) with \(y(n)<\kappa_n\),
so \(y\in W(n,y(n))\). Thus \(\W\) covers \(X\).
Given a countable \(\mathcal V\subseteq\W\), put
\begin{equation}\label{escape}
 x(n)=\sup\{\alpha+1:W(n,\alpha)\in\mathcal V\}
 \qquad(n<\omega).
\end{equation}
Since \(\kappa_n\) is regular and uncountable,
\(x(n)<\kappa_n\) for every \(n\), so \(x\in X\).
For each \(W(n,\alpha)\in\mathcal V\) we have \(\alpha<x(n)\).
Hence \(x\in X\setminus\bigcup\mathcal V\), as illustrated
in Figure~\ref{fig:cover}. This proves that \(X\) is not \Lo.

\subsection{Discrete reflection}\label{reflection}

\begin{lemma}\label{segments}
For each \(\delta<\mu^+\), \(H_\delta\) is \Lo{} in the refined topology.
\end{lemma}

\begin{proof}
Let \(\U\) be an open cover of \(H_\delta\) with no countable subcover. Then
\[
 \mathcal I=\{A\subseteq H_\delta:
    A\subseteq\bigcup\mathcal V\text{ for some countable }\mathcal V\subseteq\U\}
\]
is a proper \(\sigma\)-ideal on \(H_\delta\). We shall use compactness
of \(K\) to find a point of \(H_\delta\) none of whose neighbourhoods
in \(H_\delta\) belongs to \(\mathcal I\).

For \(A\subseteq H_\delta\)
with \(A\notin\mathcal I\), put
\[
 b(A)=\min\{\beta\le\delta:
     A\cap D_{\beta,n}\notin\mathcal I\text{ for infinitely many }n\}.
\]
This minimum exists since \(A=\bigcup_{n\ge m}(A\cap D_{\delta,n})\)
for every \(m<\omega\). For each \(\beta<b(A)\) there is \(m<\omega\)
such that
\[
 A\setminus B_{\beta,m}
   =\bigcup_{n\ge m}(A\cap D_{\beta,n})\in\mathcal I.
\]

Starting with \(\mathcal A_0=\{H_\delta\}\), define
\[
 \mathcal A_{j+1}
   =\{A\cap D_{b(A),n}:A\in\mathcal A_j,\ n<\omega\}\setminus\mathcal I,
 \qquad \mathcal A=\bigcup_{j<\omega}\mathcal A_j.
\]
Each \(\mathcal A_j\) is countable by induction. Put
\[
 S=\{b(A):A\in\mathcal A\},\qquad
 T=\{\sup E:\varnothing\ne E\subseteq S\}.
\]
For \(\varnothing\ne E\subseteq S\), the initial segment
\[
 L_E=\{\xi\in S:\xi\le\eta\text{ for some }\eta\in E\}
 \quad\text{satisfies}\quad \sup L_E=\sup E.
\]
Since \(L_E=S\) or \(L_E=S\cap\min(S\setminus L_E)\), there are
only countably many such segments. Thus \(T\) is countable.

We can now take into account all possible values of
\(\sup_{i<\omega} b(A_i)\) before choosing the \(A_i\)'s.
List \(T\) as \((\theta_i)_{i<\omega}\),
repeating each value infinitely often. Starting with \(A_0=H_\delta\),
choose strictly increasing
integers \(n_i\) such that
\[
 A_{i+1}=A_i\cap D_{b(A_i),n_i}\notin\mathcal I,\qquad
 b(A_i)\le\theta_i\ \Longrightarrow\ D_{b(A_i),n_i}\subseteq D_{\theta_i,n_i}.
\]
The first condition holds for infinitely many \(n\) by the definition
of \(b(A_i)\), and the second holds for all sufficiently large \(n\)
by eventual comparison. Thus \(A_i\in\mathcal A_i\) for every \(i\), and
\(\rho=\sup_{i<\omega}b(A_i)\le\delta\), with \(\rho\in T\).

For \(0<r<\omega\), \(i_\ell<\omega\) and \(J_\ell\in\mathcal I\)
for \(\ell<r\), we have
\[
 \bigcap_{\ell<r}(A_{i_\ell}\setminus J_\ell)
   =A_{\max_{\ell<r}i_\ell}\setminus\bigcup_{\ell<r}J_\ell
   \ne\varnothing.
\]
By compactness of \(K\), choose
\[
 x\in\bigcap_{i<\omega}\bigcap_{J\in\mathcal I}
               \cl_K(A_i\setminus J).
\]
Every open neighbourhood \(O\) of \(x\) in \(K\) satisfies
\(A_i\cap O\notin\mathcal I\) for every \(i\). Otherwise, taking
\(J=A_i\cap O\in\mathcal I\) would give
\[
 x\in\cl_K(A_i\setminus J)
   =\cl_K(A_i\setminus O)\subseteq K\setminus O,
\]
since \(O\) is open in \(K\), contrary to \(x\in O\).

For infinitely many
\(i\) we have \(\theta_i=\rho\),
and for each such \(i\),
\[
 x\in\cl_K A_{i+1}\subseteq D_{b(A_i),n_i}
    \subseteq D_{\rho,n_i}.
\]
Thus \(x\in H_\rho\subseteq H_\delta\).

Choose \(U\in\U\) and a basic neighbourhood as in~\eqref{basic} with
\[
 x\in H_\delta\cap C\cap\bigcap_{j<q}B_{\beta_j,k_j}\subseteq U.
\]
Since \(x\in H_\rho\) and \(H_{\beta_j}\cap B_{\beta_j,k_j}=\varnothing\),
each \(\beta_j<\rho\). As
\(A_{i+1}\subseteq A_i\) implies \(b(A_i)\le b(A_{i+1})\), choose
\(i\) with \(\beta_j<b(A_i)\) for all \(j<q\). For each \(j<q\),
take \(m_j\ge k_j\) with \(A_i\setminus B_{\beta_j,m_j}\in\mathcal I\).
Then
\[
 O=C\cap\bigcap_{j<q}\bigcap_{k_j\le n<m_j}(K\setminus D_{\beta_j,n})
\]
is an open neighbourhood of \(x\) in \(K\), yet
\[
 A_i\cap O\subseteq U\cup\bigcup_{j<q}
          (A_i\setminus B_{\beta_j,m_j})\in\mathcal I,
\]
a contradiction.
\end{proof}

\begin{lemma}\label{discrete-closures}
Every discrete set \(D\subseteq X\) has size at most \(\mu\).
For every \(E\subseteq X\) with \(|E|\le\mu\), the closure
\(\cl_X E\) is \Lo.
\end{lemma}

\begin{proof}
Let \(D\subseteq X\) be discrete. For each \(x\in D\), choose
\[
 N_x=X\cap C_x\cap\bigcap_{j<q_x}B_{\beta_{x,j},k_{x,j}},
 \qquad D\cap N_x=\{x\},
\]
where \(q_x<\omega\) and the cylinder \(C_x\) restricts only coordinates
below some \(r_x\) with \(1\le r_x<\omega\). For \(m<\omega\) put
\[
 P_m=\{x\res m:x\in D,\ r_x\le m\},\qquad
 P=\bigcup_{m<\omega}P_m.
\]
Here \(P_0=\varnothing\), and
\[
 |P_m|\le\prod_{k<m}|\kappa_k+1|=\kappa_{m-1}\quad(m\ge1),
 \qquad |P|\le\sum_{m\ge1}\kappa_{m-1}=\mu.
\]
For each finite sequence \(s\in P_m\) choose \(x_s\in D\) with
\(x_s\res m=s\) and \(r_{x_s}\le m\). Put
\[
 g(n)=\sup\{f_{\beta_{x_s,j}}(n):s\in P,\ |s|\le n,\ j<q_{x_s}\}.
\]
We have \(g(0)=0\). For \(n\ge1\) the number of terms is at most
\[
 \aleph_0\cdot\sum_{1\le m\le n}|P_m|
 \le\aleph_0\cdot\sum_{1\le m\le n}\kappa_{m-1}
 =\kappa_{n-1}<\kappa_n.
\]
By regularity, \(g(n)<\kappa_n\). Choose \(\gamma<\mu^+\)
with \(g<^*f_\gamma\).

Let \(y\in D\setminus H_\gamma\). Choose \(m\ge r_y\) so that
\[
 g(n)<f_\gamma(n)<y(n)\qquad(n\ge m).
\]
Put \(s=y\res m\in P_m\) and \(x=x_s\). Then \(y\in C_x\)
since \(r_x\le m\) and \(y\res m=x\res m\). For \(j<q_x\),
\begin{align*}
 y(n)&=x(n)>f_{\beta_{x,j}}(n)
     &&(k_{x,j}\le n<m),\\
 y(n)&>f_\gamma(n)>g(n)\ge f_{\beta_{x,j}}(n)
     &&(n\ge m).
\end{align*}
Thus \(y\in D\cap N_x=\{x\}\), so
\[
 D\setminus H_\gamma\subseteq\{x_s:s\in P\},
 \qquad |D\setminus H_\gamma|\le |P|\le\mu.
\]

For \(x\in D\cap H_\gamma\), each \(\beta_{x,j}<\gamma\), since
\(H_\gamma\cap B_{\beta,k}=\varnothing\) for \(\beta\ge\gamma\).
The map
\[
 x\longmapsto
 \bigl(x\res r_x,\, ((\beta_{x,j},k_{x,j}))_{j<q_x}\bigr)
 \in P\times(\gamma\times\omega)^{<\omega}
\]
is one-to-one on \(D\cap H_\gamma\). Indeed, equal images give
\[
 r_x=r_y,\qquad x\res r_x=y\res r_y,\qquad
 (\beta_{x,j},k_{x,j})=(\beta_{y,j},k_{y,j})\quad(j<q_x=q_y).
\]
Therefore
\[
 y\in D\cap C_x\cap\bigcap_{j<q_x}B_{\beta_{x,j},k_{x,j}}
   =D\cap N_x=\{x\}.
\]
Hence
\[
 |D\cap H_\gamma|\le\mu\cdot\mu^{<\omega}=\mu,\qquad
 |D|=|D\cap H_\gamma|+|D\setminus H_\gamma|\le\mu+\mu=\mu.
\]

Finally, let \(E\subseteq X\) with \(|E|\le\mu\).
For each \(x\in E\) choose \(\beta_x\) with \(x\in H_{\beta_x}\).
Since \(\mu^+\) is regular and the \(H_\beta\)'s are increasing
and closed in \(X\),
\[
 \delta=\sup_{x\in E}\beta_x<\mu^+,\qquad
 E\subseteq\cl_X E\subseteq H_\delta.
\]
By Lemma~\ref{segments}, \(H_\delta\) is \Lo. Its closed
subspace \(\cl_X E\) is therefore \Lo{} as well.
\end{proof}

This completes the proof of Theorem~\ref{main}.

\section{Further comments}\label{comments}

Let us go back to the cover \(\W\). How far can we get with the
argument of Section~\ref{attack1}?

First, \(\W\) has size \(\mu\) and no smaller subcover. Indeed,
given \(\mathcal V\subseteq\W\) of size less than \(\mu\), choose
\(m<\omega\) with \(|\mathcal V|<\kappa_m\). Put \(x(n)=\kappa_n\)
for \(n<m\) and use~\eqref{escape} for \(n\ge m\).
Then \(x(n)<\kappa_n\) for every \(n\ge m\), and again
\(x\in X\setminus\bigcup\mathcal V\).

Enumerate \(\W\) as \(\{U_\alpha:\alpha<\mu\}\) and carry out the
recursion of Section~\ref{attack1}. The resulting free sequence
\(D=\{y_\alpha:\alpha<\mu\}\) lies in some \(H_\beta\), and
\[
 \cl_X D\subseteq H_\beta
 =\bigcap_{m<\omega}\bigcup_{n\ge m}W(n,f_\beta(n)).
\]
Thus the sets \(W(n,f_\beta(n))\), \(n<\omega\), cover \(\cl_X D\).
Their indices in our enumeration must be cofinal in \(\mu\).
In the compact case finitely many of these indices would already
be cofinal, giving the desired contradiction.

What about the bounds in Section~\ref{attack2}? For
\(\mu=\aleph_\omega\) the recursion gives a free sequence of
size \(\aleph_\omega\), while Lemma~\ref{discrete-closures}
rules out even a discrete set of larger size. The argument in
Section~\ref{attack2} gives \(t(X)\ge\aleph_\omega\). Moreover,
\(U_\alpha\cap D\subseteq\{y_\xi:\xi<\alpha\}\) for every
\(\alpha<\mu\). Hence no point of \(X\) is a complete accumulation
point of \(D\), even though \(\cl_X D\) is \Lo.

As for Section~\ref{attack3}, \(X\) is linearly \Lo. The cover
\(\W\) is the union of countably many chains
\(\{W(n,\alpha):\alpha<\kappa_n\}\), one for each \(n<\omega\).
The \(n\)-th chain misses every \(x\) with \(x(n)=\kappa_n\).
In particular, consider the closed set
\[
 F=\{x\in X:x(0)=\kappa_0\}.
\]
Given any countable \(\mathcal V\subseteq\W\), taking \(m=1\)
in the construction above gives a point of \(F\) missed by
\(\mathcal V\). Thus \(F\) is not \Lo.

\begin{samepage}
Finally, fix \(x\in F\). For each successor ordinal \(\xi<\kappa_0\)
let \(x_\xi\) agree with \(x\) except that \(x_\xi(0)=\xi\).
The set \(D_x\) of these points is discrete and lies in
\(X\setminus F\). By~\eqref{basic}, every neighbourhood of \(x\)
contains \(x_\xi\) for all sufficiently large successor ordinals
\(\xi<\kappa_0\). Thus \(F\) has empty interior and
\(x\in\cl_X D_x\) for each \(x\in F\).
Can we choose one discrete set for all these points, as in
Section~\ref{attack4}? Every discrete set lies in some \(H_\beta\).
The countably many sets \(W(n,f_\beta(n))\) cover its closure
and miss a point of \(F\).

\end{samepage}

\section*{Use of artificial intelligence}
The authors used artificial intelligence systems in the preparation of this
work. ChatGPT Astra~6.2 and Fable~5.2 were used in dozens of earlier attempts
on the problem, which led to several preliminary results. ChatGPT Astra~6.3 used
all of these data to obtain the solution presented here.
All of these stages, and especially the last one, were revised
by the authors, who take full responsibility for the content of this paper.

\end{document}